\documentclass[11pt,a4paper,reqno]{amsart}
\usepackage[T1]{fontenc}
\usepackage{lmodern,amssymb}
\usepackage[expansion=false]{microtype}
\usepackage[left=21mm,right=21mm,top=21mm,bottom=21mm,headsep=5.5mm]{geometry}
\usepackage{xcolor}
\definecolor{linkblue}{RGB}{19,61,97}
\usepackage[colorlinks=true,allcolors=linkblue,bookmarksnumbered=true,
  pdftitle={Two conjectures of Fejes T\'oth on extremal volumes of four-polytopes},
  pdfauthor={Sergey Korotov},
  pdfsubject={Convex geometry (MSC 2020: 52B60, 52A40, 52B11)},
  pdfkeywords={convex four-polytopes, 600-cell, 120-cell,
    volume bounds, solid angles, simplicial fans}]{hyperref}

\newtheorem{theorem}{Theorem}
\newtheorem{lemma}[theorem]{Lemma}
\newtheorem{proposition}[theorem]{Proposition}
\newcommand{\R}{\mathbb R}
\newcommand{\B}{\mathbb B}
\newcommand{\one}{\mathbf 1}
\newcommand{\F}{\mathcal F}
\newcommand{\dd}{\,\mathrm{d}}
\DeclareMathOperator{\conv}{conv}
\newcommand{\arxivref}[1]{\href{https://arxiv.org/abs/#1}{\texttt{arXiv:#1}}}

\newcommand{\Vi}{V_{\mathrm{in}}}
\newcommand{\Vo}{V_{\mathrm{out}}}
\newcommand{\ai}{\alpha_{\mathrm{in}}}
\newcommand{\ao}{\alpha_{\mathrm{out}}}
\newcommand{\bi}{\beta_{\mathrm{in}}}
\newcommand{\bo}{\beta_{\mathrm{out}}}
\newcommand{\hi}{h_{\mathrm{in}}}
\newcommand{\ho}{h_{\mathrm{out}}}
\newcommand{\A}{\mathcal A}
\newcommand{\G}{\mathcal B}
\newcommand{\cD}{\mathcal D}
\newcommand{\cL}{\mathcal L}
\newcommand{\cR}{\mathcal R}
\newcommand{\ut}{\widetilde U}
\newcommand{\pplus}[1]{\left[#1\right]_+}
\newcommand{\tr}{^{\mathsf T}}
\DeclareMathOperator{\Lin}{span}
\DeclareMathOperator{\Int}{int}
\newcommand{\sect}[1]{Section~\ref{#1}}
\title[Extremal volumes of four-polytopes]
  {Two conjectures of Fejes T\'oth\\ on extremal volumes of four-polytopes}
\author{Sergey Korotov}
\address{Department of Business and Mathematics, M\"alardalen University\\
  Box 883, 721 23 V\"aster\aa s, Sweden}
\email{sergey.korotov@mdu.se}
\date{27 December 2026}

\makeatletter
\g@addto@macro\@setauthors{%
  \begingroup\centering\footnotesize
  \def\address#1#2{\par\smallskip #2\par}%
  \def\email#1#2{\href{mailto:#2}{\texttt{#2}}\par}%
  \addresses\endgroup
  \global\let\addresses\@empty}
\makeatother
\begin{document}
\raggedbottom
\setlength{\abovedisplayskip}{5pt plus 2pt minus 2pt}
\setlength{\belowdisplayskip}{5pt plus 2pt minus 2pt}
\setlength{\belowdisplayshortskip}{4pt plus 2pt minus 2pt}
\clubpenalty=10000
\widowpenalty=10000
\displaywidowpenalty=10000

\begin{abstract}
We prove two conjectures of L.~Fejes T\'oth from 1964. Among convex
hulls of at most $120$ points in the closed unit ball of $\mathbb R^4$,
a regular $600$-cell inscribed in the unit sphere has maximum volume.
Among convex polytopes containing the ball and having at most $120$ facets,
a regular $120$-cell circumscribed about the ball has minimum volume.
Both extremizers are unique up to orthogonal transformations. We also
derive an upper volume bound for $n\ge8$ points in the ball, sharp
exactly for $n=8$ and $n=120$. The proofs are analytic. The lower bound
uses elementary interval estimates at two parameter values.
\end{abstract}
\maketitle

\section{Introduction}

In \emph{Regular Figures}, Fejes T\'oth \cite[Ch.~X, \S49, p.~313]{FT64}
conjectured that the regular $600$-cell $\{3,3,5\}$ maximizes volume
among four-polytopes with $120$ vertices and unit circumradius, and
that its dual, the regular $120$-cell $\{5,3,3\}$, minimizes volume
among four-polytopes with $120$ facets and unit inradius.
Here the circumradius and inradius are the radii of the smallest enclosing
ball and a largest inscribed ball, respectively, in keeping with
\cite[p.~153]{FT64}.

Let $\B^4$ be the closed unit ball centred at the origin. Write $|K|$
for the four-dimensional volume of $K$ and $\|x\|$ for the Euclidean norm
of $x$. Let $P_*$ be a regular $600$-cell inscribed in $S^3=\partial\B^4$.
Its polar $Q_*=P_*^\circ$ is a regular $120$-cell circumscribed about
$\B^4$. We put
\[
 \Vi=|P_*|=\tfrac{25}{8}(\sqrt5-1)\approx3.8627,\qquad
 \Vo=|Q_*|=2820\sqrt5-6300\approx5.7117.
\]

\begin{theorem}\label{thm:main}
The following inequalities hold in $\R^4$.
\begin{enumerate}
\item[(i)] If $X$ is a nonempty set of at most $120$ points in $\B^4$, then
$|\conv X|\le\Vi$. Equality holds precisely when $X$ is the vertex set
of an orthogonal image of $P_*$.
\item[(ii)] If a convex polytope $K$ with at most $120$ facets contains
$\B^4$, then $|K|\ge\Vo$. Equality holds precisely when $K$ is an
orthogonal image of $Q_*$.
\end{enumerate}
\end{theorem}

In~(i), the unit ball $\B^4$ need not be the smallest enclosing ball
of $X$. In~(ii), it need not be a largest inscribed ball of $K$.
We allow points in the interior of $\B^4$ in~(i) and facets disjoint
from $\B^4$ in~(ii). For a ball of radius $R>0$ both bounds scale by $R^4$.

We prove the following affine bounds, with coefficients given by
\eqref{eq:calibration}.

\begin{theorem}\label{thm:affine}
There are constants $\bi>0$ and $\bo<0$ such that
\begin{align}
 |\conv X|&\le \Vi+\bi(n-120)
     &&(X\subset\B^4,\ 1\le\#X=n<\infty),\label{eq:in}\\
 |K|&\ge \Vo+\bo(N-120)
     &&(\B^4\subset K,\ K\text{ a convex polytope with }N\text{ facets}).
      \label{eq:out}
\end{align}
The equality cases are exactly those of Theorem~\ref{thm:main}.
\end{theorem}

The slopes are $\bi\approx0.00549$ and $\bo\approx-0.00484$.
Their signs imply Theorem~\ref{thm:main}.

\subsection*{Related results}
In three dimensions Fejes T\'oth's volume bounds are sharp for
$4$, $6$ and $12$ vertices in the inscribed problem and for the same
numbers of faces in the circumscribed problem \cite[Ch.~V, \S\S4--5]{Lag}.
In dimension four Gritzmann and Klee \cite[\S9.10.1]{GK} discuss the first conjecture.
Linhart \cite[Theorem~1 and Remark~1, p.~97]{Linhart} proved that the
regular $600$-cell maximizes volume among simplicial four-polytopes with
$600$ facets and fixed circumradius. The number of facets can vary even
among simplicial four-polytopes with $120$ vertices. See also Fejes
T\'oth \cite{FT55} for extremal results under restrictions on the faces.
For points on the unit sphere in $\R^d$, Horv\'ath and L\'angi \cite{HL}
solved the $d+2$ case and, for odd $d$, the $d+3$ case. For even $d$
they obtained a partial result for $d+3$ points. In dimension four
Medgyes \cite{M78} used their result to settle the seven-point case
and also solved the eight-point case. He later treated nine and ten
points \cite{M9,M10}. The maxima are unchanged for the closed ball.
Moving an interior point to the sphere along a ray from another point
can only enlarge the hull.

\subsection*{Proof strategy}
Both proofs use a complete simplicial fan. For~\eqref{eq:in}, we treat
the case $0\notin\Int(\conv X)$ separately and otherwise take one ray
per vertex of $\conv X$. For~\eqref{eq:out}, we take one ray per outward
facet normal of $K$. The normalized solid angles of the full-dimensional
cones sum to one. For each generating ray of each cone we project the
cone orthogonally onto the hyperplane perpendicular to that ray. The normalized solid angles
of all these projections sum to the number of rays. Matching the two
volume functions and their first derivatives at the cone over a facet
of $P_*$ gives the same linear system with different right-hand sides. Strict convexity gives~\eqref{eq:in} cone
by cone. For~\eqref{eq:out} we apply the divergence theorem twice and
group the integrals by dual edges. The decomposition~\eqref{eq:decomp}
reduces the proof to an inequality for triangles with signed weights
and several scalar estimates.

\section{Two solid angle identities for a complete simplicial fan}\label{sec:counts}

Let $P$ be a convex four-polytope with $0\in\Int P$. Triangulate
$\partial P$ without adding vertices and take cones from $0$ over the
resulting tetrahedra. For a compatible triangulation, order the vertices
and triangulate each polygonal face from its first vertex. In each facet,
cone from its first vertex over the triangles in the polygonal faces
that omit it. The faces containing that vertex inherit the prescribed
triangulation, since it is their first vertex as well. Each ray from $0$
meets $\partial P$ exactly once, and the affine hull of each tetrahedron
avoids $0$. The resulting simplicial fan is complete.

Let $\F$ be a finite complete simplicial fan in $\R^4$ with $N$ rays.
Its full-dimensional cones cover $\R^4$. Each is generated by four
linearly independent rays, and any two meet in a common face.
All sums over $C$ run over the full-dimensional cones of $\F$.
Choose unit vectors $v_1,\ldots,v_4$ along the generating rays of $C$
and write
\[
 U_C=(v_1,\ldots,v_4),\qquad G_C=U_C^{\mathsf T}U_C,\qquad
 \delta_C=|\det U_C|=\sqrt{\det G_C}.
\]
In particular, $\delta_C/24$ is the volume of
$\conv\{0,v_1,\ldots,v_4\}$.

For $1\le i\le4$, put
$H_i=\{x\in\R^4:x_j\ge0\text{ for all }j\ne i\}$. The coordinate
$x_i$ is free. For a real symmetric positive definite matrix $G$ of
order four, define
\begin{equation}\label{eq:AB}
 \begin{split}
 \A(G)&=\frac{1}{(2\pi)^2}\int_{[0,\infty)^4}
               \exp(-x^{\mathsf T}Gx/2)\dd x,\\
 \G(G)&=\frac{1}{(2\pi)^2}\sum_{i=1}^{4}\int_{H_i}
               \exp(-x^{\mathsf T}Gx/2)\dd x.
 \end{split}
\end{equation}
If $\gamma_4$ denotes standard Gaussian measure, the substitution
$u=U_Cx$ gives
\[
 \delta_C \A(G_C)=\gamma_4(C),\qquad
 \delta_C \G(G_C)=\sum_{i=1}^4\gamma_4(C+\R v_i).
\]
The first identity expresses the normalized solid angle of $C$, i.e.,
the fraction of $S^3$ covered by $C$. For arbitrary dimension see
Kabluchko and Zaporozhets \cite[Proposition~5.1]{KZ}. Each summand in
the second identity is the normalized solid angle in $v_i^\perp$ of
the projected cone $\pi_i(C)$, where $\pi_i$ is orthogonal projection
onto $v_i^\perp$. Indeed, $\pi_i^{-1}(\pi_i(C))=C+\R v_i$.

\begin{lemma}\label{lem:counts}
For a fan as above,
\begin{equation}\label{eq:counts}
       \sum_C\delta_C \A(G_C)=1,\qquad
       \sum_C\delta_C \G(G_C)=N.
\end{equation}
\end{lemma}

\begin{proof}
The cones cover $\R^4$ and overlap only on their boundaries, which
have Gaussian measure zero. This proves the first identity.
For the second, choose $u$ such that all four coordinates of
$U_C^{-1}u$ are nonzero for every $C$. This excludes only finitely
many hyperplanes.

Fix a unit generator $v$ of a ray. Since the fan is finite and its cones
are closed, for all sufficiently small $\varepsilon>0$ the point
$v+\varepsilon u$ belongs only to cones containing $v$. In each such
cone, $v$ is a generator, say $v_i$. With $x=U_C^{-1}u$ the coordinates
of $v+\varepsilon u$ are $1+\varepsilon x_i$ at index $i$ and
$\varepsilon x_j$ at the other indices. The former is positive and the
others are nonzero. Hence $v+\varepsilon u\in C$ if and only if $x_j>0$
for all $j\ne i$, which is equivalent to $u\in C+\R v$ for our choice
of $u$. Exactly one incident cone contains $v+\varepsilon u$ in its
interior. Integrating over $u$ and summing over the $N$ rays proves
the second identity.
\end{proof}

For fans over inscribed polytopes with $0$ in their interiors,
these identities appear in
Ivanov \cite[pp.~3--4, (2.2)--(2.6)]{IZ}, where
$\Psi_G=\G(G)/\A(G)$. For a related conjecture on angle sums see Dalla,
Larman, Mani-Levitska and Zong \cite[Remark~2, p.~277]{DLMZ}. Ivanov
\cite{IP} also compares the determinants of radial simplices with
their Gaussian solid angles.

\subsection{Two volumes associated with a regular simplicial cone}
For $-1/3<c<1$ let $G(c)=(1-c)I_4+c\one\one\tr$, where $\one$ is the
column of ones. Define
\[
 \delta(c)=\sqrt{(1-c)^3(1+3c)},\qquad
 I(c)=\delta(c)\A(G(c)),\qquad J(c)=\delta(c)\G(G(c)).
\]
The ratio $J(c)/I(c)$ also occurs in Aquila's study of spherical
coverings~\cite[\S1]{Aquila}.
Choose $U$ with $U\tr U=G(c)$. Its columns are unit vectors with
common pairwise inner product $c$. They generate a regular simplicial cone
with interior dihedral angle $\theta(c)=\arccos(c/(1+2c))$. Indeed,
the rows of $U^{-1}$ are inward facet normals and
\[
 G(c)^{-1}=\frac1{1-c}\left(I_4-\frac{c}{1+3c}\one\one\tr\right).
\]
In the regular $600$-cell five facets meet along each edge \cite[\S22.3, p.~402]{Cox}.
The corresponding cones share a two-face. They divide a small disc
perpendicular to this face at a point in its relative interior into five
equal sectors. Thus $\theta=2\pi/5$, and the corresponding parameter is
\begin{equation}\label{eq:regular}
 s=\frac{1+\sqrt5}{4}=\cos\frac{\pi}{5},\qquad
 \delta(s)=\frac{\sqrt5-1}{8},\qquad
 I(s)=\frac1{600},\qquad J(s)=\frac{120}{600},
\end{equation}
where the last two values follow from \eqref{eq:counts}.

For $-1/3<c<1$ define
\begin{equation}\label{eq:h}
 \hi(c)=\frac{\delta(c)}{24},\qquad
 \ho(c)=\frac{\delta(c)}{(1+c)(1+2c)(1+3c)}.
\end{equation}
Write $u_1,\ldots,u_4$ for the columns of $U$. The hyperplane through
these generators cuts off a simplex of volume $\hi(c)$ from their cone.
The intersection of the same cone with the four half-spaces
$u_i\cdot y\le1$ has volume $\ho(c)$. Write $y=Ux$ and consider the
ordering $x_1\ge\cdots\ge x_4\ge x_5=0$. The largest inner product is
$u_1\cdot y$, since $(G(c)x)_1-(G(c)x)_j=(1-c)(x_1-x_j)$.
The change of variables $z_j=x_j-x_{j+1}$ has determinant one and
gives $\sum_{j=1}^4(1+(j-1)c)z_j\le1$. All $24$ orderings contribute
equally, giving \eqref{eq:h}.

For each nonempty $S\subseteq\{1,2,3,4\}$ put
$p_S=\sum_{i\in S}u_i/(1+(\#S-1)c)$. The simplex for this ordering
has vertices $0$ and $p_{\{1,\ldots,j\}}$ for $1\le j\le4$.
For $c=s$, take $u_1,\ldots,u_4$ to be the vertices of a facet of $P_*$.
We check that each such simplex lies in $Q_*$. Fix a vertex $u$ of $P_*$.
At any other vertex some incident edge increases
$u\cdot x$, since the incident edge directions generate the tangent
cone. The maximum over vertices other than $u$ is therefore attained
at a neighbour and equals $s$. Thus $u\cdot p_S=1$ if $u=u_i$ for
some $i\in S$, and otherwise
\[
 u\cdot p_S\le\frac{(\#S)s}{1+(\#S-1)s}<1 .
\]
Thus all inequalities defining $Q_*$ hold. Conversely, in each cone the
four inequalities $u_i\cdot y\le1$ are necessary for membership in $Q_*$.
The simplices therefore fill $Q_*$, and substitution of $s$ gives
\begin{equation}\label{eq:model}
 600\hi(s)=\Vi,\qquad 600\ho(s)=\Vo.
\end{equation}

\subsection{Matching the values and the derivatives}
For $\ell(c)=\arccos c$ we have
\begin{equation}\label{eq:angles}
 I'(c)=\frac{3\ell(c)\theta'(c)}{2\pi^2},\qquad
 J'(c)=\frac{3\theta'(c)}{\pi}.
\end{equation}
Indeed, express a standard Gaussian vector in the generator basis and
rescale each coordinate to unit variance. The covariance before rescaling
is $G(c)^{-1}$, so the common correlation after rescaling is
$\rho=-c/(1+2c)=-\cos\theta$. Thus $I$ and $J/4$ are the positive
orthant probabilities in dimensions four and three, respectively.

For either density $\phi$ with correlation matrix $\Sigma$,
differentiation gives
\[
 \partial_\rho\phi=\phi\sum_{i<j}
 \big((\Sigma^{-1}x)_i(\Sigma^{-1}x)_j-(\Sigma^{-1})_{ij}\big)
 =\sum_{i<j}\partial_{ij}\phi .
\]
Gaussian decay is locally uniform in $c$. Integrating twice by parts
gives, per pair, the joint density $1/(2\pi\sin\theta)$ at zero times
the conditional probability that the remaining coordinates are positive.
For one remaining coordinate the probability is $1/2$. For two, the
conditional precision matrix is proportional to the corresponding
principal submatrix of $G(c)$. The conditional correlation is $-c$,
and the two half-planes for an isotropic Gaussian form a wedge of
angle $\ell(c)$. The probability is $\ell(c)/(2\pi)$. There are
six pairs for $I$ and three for $J/4$. Thus $\rho'=\sin\theta\,\theta'$
gives \eqref{eq:angles}.

For each $j\in\{\mathrm{in},\mathrm{out}\}$ choose $\alpha_j,\beta_j$
so that $h_j(c)-\alpha_j I(c)-\beta_j J(c)$ and its derivative vanish
at $s$. Since $I'(s)/J'(s)=1/10$, this gives the system
\begin{equation}\label{eq:calibration}
 \begin{pmatrix}1&120\\1/10&1\end{pmatrix}
 \begin{pmatrix}\alpha_j\\\beta_j\end{pmatrix}
 =
 \begin{pmatrix}600h_j(s)\\\pi h_j'(s)/(3\theta'(s))\end{pmatrix}.
\end{equation}
Its determinant is $-11$. To evaluate the second entry on the right, use
\[
 \theta'=\frac{-1}{(1+2c)\sqrt{(1+c)(1+3c)}},\quad
 \frac{\delta'}{\delta}=\frac{-6c}{(1-c)(1+3c)},\quad
 \frac{\ho'}{\ho}=\frac{\delta'}{\delta}-\sum_{k=1}^3\frac{k}{1+kc}.
\]
Denoting this entry by $m_j$, we obtain
\begin{equation}\label{eq:derivatives}
 m_{\mathrm{in}}=\frac{\pi s(1+2s)\sqrt{1-s^2}}{12},\qquad
 m_{\mathrm{out}}=\frac{\pi(195-79\sqrt5)}{30}\sqrt{1-2\sqrt5/5}.
\end{equation}
In particular $0.31<m_{\mathrm{in}}<0.34$ and $0.62<m_{\mathrm{out}}<0.63$.
Solving \eqref{eq:calibration} gives
\[
  \beta_j=\frac{60h_j(s)-m_j}{11},\qquad
  \alpha_j=\frac{120m_j-600h_j(s)}{11}.
\]
Thus $\bi>0$, $\bo<0$ and
$\ai>(120\cdot0.31-3.87)/11=3.03>\pi^2/4$.
We use the fan over $\partial P_*$ only at $c=s$. All derivatives
refer to a single cone.

\begin{lemma}\label{lem:rigidity}
If every maximal cone of a finite complete simplicial fan in $\R^4$
has unit generators with Gram matrix $G(s)$, the fan is the one over
$\partial P_*$ up to an orthogonal transformation.
\end{lemma}

\begin{proof}
Match one cone by an orthogonal transformation. Across a common facet
the three shared vectors determine the projection of the fourth onto
their span, since its three inner products are prescribed. There are
two unit solutions, one on each side. The neighbouring cone must use
the other solution. The adjacency graph is connected, since a generic
polygonal path joining two interior points avoids all faces of
codimension at least two and crosses facets in their relative interiors.
The match therefore extends to every cone. By completeness the two
fans coincide.
\end{proof}

\section{Upper volume bounds}\label{sec:inside}

Let $M_4(n)$ denote the maximum volume of the convex hull of at most $n$
points in $\B^4$. Varying the regular cone gives a family of affine
bounds that includes \eqref{eq:in}. At $n=8$ the argument recovers
the result of Medgyes \cite{M78}, whose proof uses sum-of-squares
certificates checked in exact arithmetic.

\begin{proposition}\label{prop:eight}
For integers $n\ge5$ we have $M_4(n)\le(n-4)/6$, with equality if and only if $n=8$.
For each integer $n\ge8$ the equation $J(c_n)/I(c_n)=n$ has a unique
solution $c_n\in[0,1)$, and
\[
 M_4(n)\le\frac{\hi(c_n)}{I(c_n)} .
\]
This bound is attained exactly for $n=8$ and $n=120$.
The respective maximizers, unique up to orthogonal transformations,
are the regular $16$-cell $\conv\{\pm e_1,\ldots,\pm e_4\}$ and $P_*$.
\end{proposition}

\begin{proof}[Proof of \eqref{eq:in} and Proposition~\ref{prop:eight}]
Let $G$ be positive definite and symmetric with unit diagonal.
Let $S_i$ reverse the sign of coordinate $i$. Splitting each integral
over $H_i$ in \eqref{eq:AB} at $x_i=0$ gives the first identity below.
The second holds because every off-diagonal entry changes sign twice.
\[
 \mathcal E(G):=\G(G)-4\A(G)=\sum_{i=1}^4\A(S_i G S_i),
 \qquad \frac14\sum_{i=1}^4 S_i G S_i=I_4.
\]
Distinct quadratic forms differ on an open subset of the positive
orthant, so strict convexity of the exponential gives strict convexity
of $\A$ and hence of $\mathcal E$. Jensen's inequality gives
$\mathcal E(G)\ge4\A(I_4)=1/4$, with equality only at $G=I_4$.

Put $F(c)=\A(G(c))$ and $E(c)=\mathcal E(G(c))$. Locally uniform
Gaussian decay permits differentiation under the integral. The factor
$-\sum_{i<j}x_ix_j$ gives $F'<0$. Since $E$ is strictly convex with
a minimum at $0\in(-1/3,1)$, we have
$E'(0)=0$ and $E'(c)>0$ for $c>0$. For $0\le c<1$ set
\[
 D_c=FE'-F'E>0,\qquad
 \beta_c=\frac{-F'}{24D_c}>0,\qquad
 \alpha_c+4\beta_c=\frac{E'}{24D_c}\ge0 ,
\]
where the functions on the right are evaluated at $c$. Thus
$\Phi_c=\alpha_c\A+\beta_c\G=(\alpha_c+4\beta_c)\A+\beta_c\mathcal E$
is strictly convex. By construction $\Phi_c(G(c))=1/24$ and
$\left.\frac{\mathrm d}{\mathrm dx}\Phi_c(G(x))\right|_{x=c}=0$. This derivative
is the sum of the six partial derivatives in the independent off-diagonal
entries. They are equal by permutation symmetry, hence all zero. Therefore
\begin{equation}\label{eq:point}
 \frac1{24}\le\alpha_c\A(G)+\beta_c\G(G),
 \qquad\text{with equality precisely at }G=G(c).
\end{equation}
Multiplying $\Phi_c(G(x))-1/24$ by $\delta(x)$ gives the matching
conditions of \eqref{eq:calibration} at $c=s$. Thus
$(\alpha_s,\beta_s)=(\ai,\bi)$. At $c=0$, $E(0)=1/4$ gives
$(\alpha_0,\beta_0)=(-2/3,1/6)$.

Suppose $0\in\Int P$ for $P=\conv X$, where $X\subset\B^4$ and $\#X\le n$. Form the fan
of \sect{sec:counts} over a triangulation of $\partial P$ with $N\le n$
vertices. Write the vertices of the tetrahedron corresponding to $C$
as $r_{C,i}v_i$ with $0<r_{C,i}\le1$. By \eqref{eq:point} and \eqref{eq:counts},
\begin{equation}\label{eq:radial}
 |P|=\frac1{24}\sum_C\delta_C\prod_{i=1}^4 r_{C,i}
 \ \le\ \frac1{24}\sum_C\delta_C
 \ \le\ \alpha_c+\beta_c N\ \le\ \alpha_c+\beta_c n .
\end{equation}
Taking $c=s$ gives \eqref{eq:in}. If $0\notin\Int P$, separation puts
$P$ in a half-ball, so $|P|\le\pi^2/4<\ai<\ai+\bi n$ and \eqref{eq:in}
is strict.

For $n\ge5$ compactness and continuity give a maximizer of positive
volume. It cannot lie in a half-ball. Indeed, in orthonormal coordinates
$(y,h)$ with $h\ge0$, the map $(y,h)\mapsto(3y,4h-1)/\sqrt{10}$ sends
the half-ball into $\B^4$ since $9\|y\|^2+(4h-1)^2\le10+7h^2-8h\le10$.
It multiplies volume by $27/25$. Thus \eqref{eq:radial} bounds $M_4(n)$
for every $c$, giving $(n-4)/6$ at $c=0$.

The ratio $J/I=4+E/F$ is strictly increasing on $[0,1)$, since
\[
 \left(\frac{J}{I}\right)'=\frac{FE'-F'E}{F^2}=\frac{D_c}{F^2}>0 .
\]
It increases from $8$ to infinity. Indeed, $F(0)=1/16$,
$I=\delta F\to0$ as $c\to1$, and \eqref{eq:angles}
with $J(0)=1/2$ gives $J=3\theta/\pi-1$ with positive limit.
At the unique $c_n$ we obtain
\[
 \alpha_{c_n}+\beta_{c_n}n=\frac1{24F(c_n)}=\frac{\hi(c_n)}{I(c_n)} .
\]
This improves strictly on every other member of the family by
\eqref{eq:point} applied to $G(c_n)$ with $c\ne c_n$.

Equality in \eqref{eq:radial} requires $N=n$, all radii equal to one,
and $G_C=G(c)$ for every cone. Around a two-face $k$ cones give
$k\theta(c)=2\pi$. Since $\pi/3<\theta(c)\le\pi/2$, only $k=4,5$
are possible, corresponding to $c=0,s$. At $c=0$ adjacent cones share
three orthonormal generators and the other two generators are opposite.
By connectedness as in Lemma~\ref{lem:rigidity}, the fan consists of
the $16$ orthants, with eight rays. At $c=s$ that lemma gives the fan
of $P_*$, with $120$ rays. Conversely the two models attain the bounds
by $16/24=2/3$ and \eqref{eq:model}, respectively.
\end{proof}

The table compares the bounds, rounded to four decimal places.
\[
 \begin{array}{lrrrr}
 n &9&10&24&60\\ \hline
 \hi(c_n)/I(c_n)&0.8280&0.9782&2.2508&3.3106\\
 (n-4)/6&0.8333&1.0000&3.3333&9.3333\\
 \Vi+\bi(n-120)&3.2538&3.2593&3.3361&3.5336
 \end{array}
\]
For the regular $4$-simplex inscribed in $S^3$, $c=-1/4$ gives $J/I=5$
by \eqref{eq:counts}, and $\hi/I$ equals its volume. For $c<0$ both
$E'$ and $F'$ are negative, so the coefficients with the signs used
above cannot give stationarity. Thus the argument for the bound at $c_n$
does not extend to $5\le n<8$.

\section{Edge integrals for the lower volume bound}\label{sec:flux}
Suppose $\B^4\subset K$ and let $u_1,\ldots,u_N$ be the outward unit
normals to the facets of $K$. Translate the facet hyperplanes
inwards until they are tangent to $\B^4$. This gives
\[
 Q=\{x:u_i\cdot x\le1,\ i=1,\ldots,N\}\subset K,\qquad
 P=Q^\circ=\conv\{u_1,\ldots,u_N\}.
\]
Each $u_i$ satisfies every other inequality strictly, so $Q$ still has
$N$ facets. Since $Q\subset K$ is bounded, $0\in\Int P$.

The cone argument of \sect{sec:inside} gives an upper bound where we
need a lower bound. For a tetrahedron $T$ in a triangulation of
$\partial P$, the dual vertex $p_T$, defined by $u_i\cdot p_T=1$
at the four vertices $u_i$ of $T$, can lie outside the cone $C$ over $T$.
Intersecting $C$ with just the four half-spaces for $T$ can give
a strict superset of $Q\cap C$.
For example, take $u=(1,1,1,1)/2$, $w=(1,1,-1,0)/\sqrt3$ and
$P=\conv\{\pm e_1,\pm e_2,\pm e_3,\pm u,w\}$. The facet
$T=\conv\{e_1,e_2,e_3,u\}$ has $p_T=(1,1,1,-1)\notin C$.
The point $e_1+e_2\in C$ satisfies the four inequalities for $T$,
but $w\cdot(e_1+e_2)=2/\sqrt3>1$.

Write $\alpha=\ao$ and $\beta=\bo$. We express $|Q|-\alpha-\beta N$
as a sum of integrals over the edges of $Q$. Radial projection from $0$
accounts for $\alpha$, and projections from the $N$ contact points
account for $\beta N$.

\subsection{The first divergence identity}
Put
\begin{equation}\label{eq:L}
 C=\frac{\alpha}{4\pi^2},\quad D=-\frac{\beta}{8\pi},\quad
 \psi(z)=\int_0^1\frac{\dd x}{1+zx^2},\qquad
 L(z)=\frac1{24}+C\psi'(z)+Dz^{-3/2}\quad(z>0).
\end{equation}
The singular term in $L$ will account for the number of facets.
In the affine hull of facet $i$ use coordinates $y$ centred at $u_i$.
For $z=\|y\|^2>0$, differentiation of $2z\psi'=(1+z)^{-1}-\psi$ gives
\[
 \operatorname{div}(2yL(z))=6L+4zL'=\frac14-\frac{2C}{(1+z)^2}.
\]
The derivative of the radial projection $y\mapsto(u_i+y)/\|u_i+y\|$
has two singular values $(1+z)^{-1/2}$ transverse to $y$ and one
$(1+z)^{-1}$ along $y$. Its three-dimensional Jacobian is $(1+z)^{-2}$.
Coning the facets from the origin gives total facet volume $4|Q|$.
Their radial images tile $S^3$, whose surface area is $2\pi^2$.
Remove a small three-ball of radius $\eta$ about $u_i$ from each
facet. The flux through the inner sphere is $-8\pi\eta^3 L(\eta^2)\to\beta$.
Thus the total flux through the original facet boundaries equals
$|Q|-\alpha-\beta N$.

For an edge $e=[u_i,u_j]$ of $P$ set
$g_e=u_i\cdot u_j$, $t_e=(1-g_e)/(1+g_e)$ and
$\delta_e=\sqrt{1-g_e^2}$. Since $0\in\Int P$, no edge joins
antipodal vertices, so $-1<g_e<1$. The ridge $D_e$ of $Q$ dual to
$e$ is a polygon. The orthogonal projection $p_e=(u_i+u_j)/(1+g_e)$
of $0$ onto its plane is at distance $\sqrt{t_e}$ from either contact
point. Within facet $i$, the outward unit normal along $D_e$ is
$(u_j-g_e u_i)/\delta_e$. For $p_e+Y\in D_e$ its inner product with
$p_e+Y-u_i$ is $(1-g_e)/\delta_e=\sqrt{t_e}$. Hence the two facets
contribute a total flux of $4\sqrt{t_e} L(t_e+\|Y\|^2)$ per unit area.
Using $2\sqrt{t_e}=\delta_e(1+t_e)$ gives
\begin{equation}\label{eq:ridge}
 |Q|-\alpha-\beta N
 =2\sum_e\delta_e(1+t_e)\int_{D_e-p_e} L(t_e+\|Y\|^2)\dd Y .
\end{equation}

\subsection{Signed heights}
Triangulate $\partial P$ as in \sect{sec:counts}. Identify each simplex
$S$ with its vertex index set, so that $\#S=\dim S+1$. Write
\[
 U_S=(u_i)_{i\in S},\quad G_S=U_S\tr U_S,\quad
 q_S=G_S^{-1}\one,\quad \delta_S=\sqrt{\det G_S},\quad
 p_S=U_Sq_S,\quad v_S=\|p_S\|^2=\one\tr q_S .
\]
Here $\one$ has the appropriate length. The columns of $U_S$ are
linearly independent since $S$ lies in a supporting hyperplane of $P$
that does not contain $0$.
The point $p_S$ is the nearest point to $0$ satisfying
$u_i\cdot p_S=1$ for $i\in S$. In particular $v_S>1$ if $\#S\ge2$.
For $E=S\setminus\{i\}\ne\varnothing$ let $n$ be the direction of
the orthogonal projection of $u_i$ onto $(\Lin E)^\perp$, normalized
to length one. Here $\Lin E$ denotes the linear span of the vertices
indexed by $E$. The projection has length $\delta_S/\delta_E$. Hence
\begin{equation}\label{eq:height}
 p_S-p_E=h_{S,E}n,\qquad
 h_{S,E}=(q_S)_i\delta_S/\delta_E,\qquad v_S=v_E+h_{S,E}^2 .
\end{equation}
These heights can be negative.

\subsection{The second divergence identity}
For $-1<g<1$ and $v>1$ put
\begin{equation}\label{eq:W}
 \tau(g)=\frac{1-g}{1+g},\qquad
 W(g,v)=(1+\tau(g))\int_0^1 L\big((1-x)\tau(g)+x(v-1)\big)\dd x .
\end{equation}
In the plane of $D_e$ put $r=\|Y\|^2$, $t_e=\tau(g_e)$ and $v=1+t_e+r$.
Since $rW(g_e,v)=(1+t_e)\int_{t_e}^{t_e+r} L(z)\dd z$, we have
\[
 \operatorname{div}(YW(g_e,v))=2\frac{\mathrm d}{\mathrm dr}(rW(g_e,v))
 =2(1+t_e)L(v-1).
\]
Each side of $D_e$ is dual to a two-face of $P$ containing $e$.
In the triangulation of that face, let $F$ be the triangle containing $e$.
Projecting its third vertex onto $(\Lin e)^\perp$ gives an outward
normal to the side. The signed distance from $p_e$ to the line
containing the side is $h_{F,e}$, even if $p_e\notin D_e$.

For a triangle $F$ with incident tetrahedra $T,T'$, measure $w$ from
$p_F$ along the unit normal to $\Lin F$ pointing towards the vertex of $T$
opposite $F$. The two opposite vertices lie on different sides of
$\Lin F$ by the fan property. The points $p_{T'}$ and $p_T$ are
vertices of $Q$, possibly equal. Their coordinates satisfy
\[
 l_F=-h_{T',F}\le r_F=h_{T,F},
\]
since their defining half-spaces contain both points. For each
$i\in F$ let $g_i=u_j\cdot u_k$ with $\{j,k\}=F\setminus\{i\}$.
Applying the planar divergence theorem in \eqref{eq:ridge} and using
$\delta_e h_{F,e}=\delta_F(q_F)_i$ for $e=\{j,k\}$ gives
\begin{equation}\label{eq:edge}
 |Q|-\alpha-\beta N=
 \sum_F\delta_F\int_{l_F}^{r_F}
       \sum_{i\in F}(q_F)_i W(g_i,v_F+w^2)\dd w .
\end{equation}

To see why this also holds for nonsimple $Q$, note that a triangle
internal to a facet of $P$ gives $p_T=p_{T'}$ and hence $l_F=r_F$.
All triangles subdividing a polygonal two-face of $P$ share the same
affine hull, point $p_F$ and dual segment. For a diagonal $e$ of that
face, the projections of the two opposite vertices onto $(\Lin e)^\perp$
give opposite unit normals after normalization. The point $p_e$, the
factor $\delta_e$ and the function $W(g_e,v)$ are common to both
triangles, so the two signed contributions cancel pointwise.
Each boundary edge occurs once in that face. The cancellation persists
if the boundary integrands are multiplied by any common bounded
measurable function of $v=v_F+w^2$.

\section{A correction along the dual edges}\label{sec:local}

\subsection{The regular model}
Write
\[
 f(c)=\frac3{1+2c},\quad v(c)=\frac4{1+3c},\quad
 a=f(s),\quad v_*=v(s),\quad c_v=\frac{4/v-1}{3}.
\]
Thus $f(c)$ and $v(c)$ are the values of $v_S$ for an equilateral
triangle and a regular tetrahedron, respectively, whose vertices
have common pairwise inner product $c$.
For $c$ near $s$ and $v>1$ set
\[
 R_0(c,v)=f(c)\int_0^1 W(c,f(c)+(v-f(c))x^2)\dd x .
\]
This definition gives the antiderivative identity
\[
 wR_0(c,f(c)+w^2)=f(c)\int_0^w W(c,f(c)+r^2)\dd r .
\]
For every $v>1$, including $v<f(c)$, integration of the derivative
of $xW(c,f(c)+(v-f(c))x^2)$ gives
\begin{equation}\label{eq:R0}
 R_0+2(v-f(c))\partial_v R_0=f(c)W(c,v).
\end{equation}

\begin{lemma}\label{lem:flag}
For $c$ in a neighbourhood of $s$,
\begin{equation}\label{eq:regularflux}
 \delta(c)v(c) R_0(c,v(c))=\ho(c)-\alpha I(c)-\beta J(c).
\end{equation}
\end{lemma}
\begin{proof}
Each of the $24$ orderings in \sect{sec:counts} gives a base tetrahedron
$[u_i,p_e,p_F,p_T]$ in $u_i\cdot x=1$, with $\{i\}\subset e\subset F\subset T$.
For fixed $i$ the six tangent cones of these tetrahedra at $u_i$,
translated by $-u_i$, partition the projection of the original cone
onto $u_i^\perp$. Indeed, $p_e-u_i,p_F-u_i,p_T-u_i$ are positive
multiples of successive partial sums of the three vectors $u_j-cu_i$,
$j\ne i$, and the six orderings correspond to sorting the coefficients
in this basis.

We compute all three contributions for one ordering.
Put $t=\tau(c)$, $r=\sqrt t$, $h=h_{F,e}$ and $k=h_{T,F}$. The lengths
$r,h,k$ are positive by \eqref{eq:height} and regularity. Take $n=(p_T-p_F)/k$ and write
\[
 x=u_i+\lambda\big[p_e-u_i+\mu(p_F-p_e+wn)\big],\qquad
 0\le\lambda,\mu\le1,\quad 0\le w\le k .
\]
The three increments $p_e-u_i,p_F-p_e,n$ are mutually orthogonal
with lengths $r,h,1$. Consequently the Jacobian is $rh\lambda^2\mu$,
and $\|x\|^2=1+\lambda^2 Z$ with $Z=t+\mu^2(h^2+w^2)$.

The pyramid over this tetrahedron has height one. Relative to the
measure $rh\mu\dd\mu\dd w$, its volume has density
$\frac14\int_0^1\lambda^2\dd\lambda=1/12$. The corresponding densities
for the normalized spherical measures of the radial images from $0$
and $u_i$ are
\[
 \frac1{2\pi^2}\int_0^1\frac{\lambda^2\dd\lambda}{(1+\lambda^2 Z)^2}
       =-\frac{\psi'(Z)}{2\pi^2},\qquad
 \frac{1}{4\pi Z^{3/2}} .
\]
For the latter projection the face $\lambda=1$ has area element
$h\mu\dd\mu\dd w$ and distance $r$ from $u_i$, giving the radial
Jacobian $r/Z^{3/2}$. Over all orderings these three quantities integrate
to $\ho(c),I(c),J(c)$, respectively.

The linear combination of the densities with coefficients
$1,-\alpha,-\beta$ equals $2L(Z)$. Since $1+t+h^2=f(c)$ and
$f(c)+k^2=v(c)$, substituting $\xi=\mu^2$ gives the contribution
\[
 \frac{rh}{1+t}\int_0^k W(c,f(c)+w^2)\dd w
 =\frac{\delta_e h}{2}\frac{k}{f(c)}R_0(c,v(c))
 =\frac{\delta(c)v(c)}{24}R_0(c,v(c)).
\]
Here $r/(1+t)=\delta_e/2$ accounts for one of the two facets incident to the ridge.
The last equality uses $\delta_e h=\delta_F f(c)/3$ and
$\delta_F k=\delta(c)v(c)/4$ from \eqref{eq:height}. Summing the
$24$ contributions proves \eqref{eq:regularflux}.
\end{proof}

Set
\begin{equation}\label{eq:defs}
 \begin{aligned}
 A(v)&=R_0(s,v),& B(v)&=\partial_c R_0(s,v),\\
 w_0(v)&=W(s,v),& \gamma(v)&=\partial_g W(s,v).
 \end{aligned}
\end{equation}
In both partial derivatives $v$ is fixed. By \eqref{eq:calibration}
and Lemma~\ref{lem:flag}, the function $R_0(c_v,v)$ and its first
derivative vanish at $v_*$, so
\begin{equation}\label{eq:zero}
 A(v_*)=0,\qquad A'(v_*)+B(v_*)c'_{v_*}=0.
\end{equation}

\subsection{Auxiliary inequalities}
Fix $d_0=1-s$ and $b=1479/1250=1.1832$. Then $1<a<v_*<b$.
We chose $b$ to satisfy both \eqref{eq:jump} and $3b\gamma(b)>B(b)$.
Numerical exploration put the corresponding equality points near
$1.18195$ and $1.18370$, respectively. In \sect{sec:scalar} we verify
both strict inequalities at the rational cutoff independently of
these approximations and explain why the margins vary in opposite directions.
Every terminating decimal used as a bound denotes a rational number.

\begin{lemma}\label{lem:scalar}
The following inequalities hold for $1<v\le b$.
\begin{align}
 A''&>0,\quad B>0,\quad B'<0,\quad
 \kappa:=-B-2vB'>0,\quad 3v\gamma>B,\label{eq:signs}\\
 A(b)&>\big[\tfrac32(1-1/b)-d_0\big] B(b).\label{eq:jump}
\end{align}
Moreover, $L(z)>0$ for $z\ge b-1$, and $W(g,b)>0$ if
$0<(1-g)/(1+g)\le b-1$.
\end{lemma}

\begin{lemma}\label{lem:triangle}
For a triangle $F$ with $v_F\le v\le b$ put
$y=1/v_F$, $\lambda_i=y(q_F)_i$ and $d_i=1-g_i$. Define
\[
 R_v(t)=W(1-t,v)-w_0(v)+\gamma(v)(t-d_0),\qquad
 \cR=\sum_{i\in F}\lambda_i R_v(d_i).
\]
Then
\begin{equation}\label{eq:remainder}
 \cR\ge0 .
\end{equation}
\end{lemma}

We prove Lemmas~\ref{lem:triangle} and~\ref{lem:scalar} in
Sections~\ref{sec:triangle} and~\ref{sec:scalar}, respectively.
The only estimates from \sect{sec:scalar} used in \sect{sec:triangle}
are \eqref{eq:CD}, which follow directly from \eqref{eq:calibration}.
First we show how the lemmas imply \eqref{eq:out}.

\subsection{Grouping the endpoint terms by tetrahedron}
For each triangle $F$ let $m=m_F=\sum_{i\in F}d_i/3$. Then $1-m$ is
the mean of the three inner products $g_i$. We linearize $R_0(c,v)$ in $c$ about $s$,
evaluate the result at $c=1-m$ and truncate at $v=b$. This gives
\[
 \ut(m,v)=A(v)+B(v)(d_0-m),\qquad
 U(m,v)=
 \begin{cases}\ut(m,v),&1<v\le b,\\ 0,&v>b.\end{cases}
\]
Put $\cD(v)=A(v)+B(v)(c_v-s)$ for $1<v\le b$.
Since $B$ and $c_v$ decrease, \eqref{eq:zero} and convexity of $A$ yield
\begin{equation}\label{eq:D}
 \cD(v)\ge A(v)+B(v_*)(c_v-s)
 \ge \frac{4B(v_*)}{3v v_*^2}(v-v_*)^2.
\end{equation}
Indeed, $(B(v)-B(v_*))(c_v-s)\ge0$. Use the tangent to $A$ at $v_*$
and the identity
\[
 c_v-s-c'_{v_*}(v-v_*)=\frac{4(v-v_*)^2}{3v v_*^2}.
\]

For a simplex $S$ define
\[
 E_S=\left\|\sum_{i\in S}u_i-\frac{\#S}{v_S}p_S\right\|^2
     =\left\|\sum_{i\in S}u_i\right\|^2-\frac{(\#S)^2}{v_S}.
\]
For a tetrahedron $T$ let $\bar g$ be the mean of the six pairwise inner products of its vertices.
Then $E_T=12(\bar g-c_v)$ at $v=v_T$. For $v_T\le b$ we have
\begin{equation}\label{eq:tet}
 \sum_{F\subset T}\delta_F h_{T,F}U(m_F,v_T)
 =\delta_Tv_T\left(\cD(v_T)+\frac{B(v_T)}6 E_T\right)\ge0 ,
\end{equation}
where $F$ runs over the four triangles.
In fact $G_Tq_T=\one$ gives
$\sum_i(q_T)_i\sum_{j\ne i}u_i\cdot u_j=4-v_T$, hence
\[
 \sum_i(q_T)_i(1-m_{T\setminus\{i\}})=2v_T\bar g-(4-v_T)/3.
\]
Subtracting $sv_T$ gives $v_T(c_v-s+E_T/6)$ at $v=v_T$.
Together with \eqref{eq:height} this proves \eqref{eq:tet}, without
any sign condition on the coordinates of $q_T$. If $v_T>b$ the sum
on the left is zero.

\subsection{The remainder along a dual edge}
For $v=v_F+w^2\le b$ let $y,d_i,\lambda_i$ be as in Lemma~\ref{lem:triangle} and put
\[
 \sigma=y-1/a,\qquad \varepsilon=E_F/3=3(1-y)-2m,\qquad \chi=d_0-m .
\]
Summing $G_F\lambda=y\one$ gives $\sum_i\lambda_i d_i=3m-3(1-y)$. Thus
\begin{equation}\label{eq:chi}
 \chi=(3\sigma+\varepsilon)/2,\qquad
 d_0-\sum_i\lambda_i d_i=\chi+\varepsilon .
\end{equation}
Define
\[
 \cL_F(w)=y\left(\sum_i(q_F)_i W(g_i,v)
     -\frac{\mathrm d}{\mathrm dw}[w\ut(m,v_F+w^2)]\right),
\]
taking the derivative before truncation even at $v=b$. We claim that
\begin{equation}\label{eq:residual}
 \cL_F(w)=\cR+\frac32\kappa\sigma^2+
 \frac{\varepsilon}{2}\big[3\gamma-B/v+\kappa(y-1/v)\big].
\end{equation}
To verify this put $H=A+2vA'$. By \eqref{eq:R0},
$w_0=H/a-2A'$. Differentiation of \eqref{eq:R0} at fixed $v$ gives
\[
 B+2(v-a)B'-2f'(s)A'=f'(s)w_0+a\gamma .
\]
Using $f'(s)=-2a^2/3$ and $w_0+2A'=H/a$ yields
\begin{equation}\label{eq:gamma}
 \gamma=B/a+2(v/a-1)B'+2H/3,\qquad
 \gamma+\kappa/a+2B'=2H/3 .
\end{equation}
Now \eqref{eq:chi} gives
\begin{align*}
 \cL_F-\cR&=w_0+\gamma(\chi+\varepsilon)-y(A+B\chi)-2(vy-1)(A'+B'\chi)\\
 &=-\sigma H+\gamma\varepsilon+(\gamma+y\kappa+2B')\chi\\
 &=(\gamma+H/3)\varepsilon+\kappa\sigma \chi .
\end{align*}
Expanding $\chi$ by \eqref{eq:chi} and using \eqref{eq:gamma} and
$(B+\kappa)/v=-2B'$ proves \eqref{eq:residual}.

Since $y\ge1/v$, Lemmas~\ref{lem:scalar} and~\ref{lem:triangle} imply
$\cL_F\ge0$. Equality requires $\sigma=\varepsilon=0$. As shown at
the start of \sect{sec:triangle}, $yp_F$ is the circumcentre of $F$.
The condition $E_F=0$ makes it the centroid as well.
Hence $F$ is equilateral, and $y=1/a$ gives $g_i=s$ for all three edges.

\subsection{Integration and the equality case}
If $v_F\le b$, then $\varepsilon\ge0$ implies $m\le\frac32(1-1/b)$,
so \eqref{eq:jump} gives $U(m,b)>0$. Set
$\mathcal I_F=[l_F,r_F]\cap\{w:v_F+w^2<b\}$.
For $v_F<b$ let $\rho=\sqrt{b-v_F}$. Direct integration gives
\begin{align}
 \int_{\mathcal I_F}\frac{\mathrm d}{\mathrm dw}
    [w\ut(m,v_F+w^2)]\dd w
 &=h_{T,F}U(m,v_T)+h_{T',F}U(m,v_{T'})+J_F,\label{eq:trunc}\\
 J_F&=\rho U(m,b)
 \big(\one_{\{l_F<-\rho\le r_F\}}+\one_{\{l_F\le\rho<r_F\}}\big).
 \notag
\end{align}
If $l_F<r_F=-\rho$, the integral is zero and $J_F=\rho U(m,b)$
cancels the term $h_{T,F}U(m,v_T)=-\rho U(m,b)$. For $\rho=l_F<r_F$
the same cancellation occurs with the term for $T'$.
For $v_F\ge b$ the integration set is empty and both endpoint terms
vanish, so set $J_F=0$. In particular, if $v_F=b$ the only possible
contact is at $w=0$, where the factor $w$ vanishes.

The level set $v=b$ has zero length on every dual segment.
Let $\mathcal O$ denote the contribution from $v>b$ in \eqref{eq:edge}.
Regroup these terms as integrals over the polygon boundaries in \sect{sec:flux}.
On $D_e$ we have $v=1+t_e+\|Y\|^2$, where $Y$ is measured from $p_e$.
Subtract the planar divergence formula on $D_e\cap\{v\le b\}$ from
that on $D_e$. This subtraction leaves the flux through the part of
$\partial D_e$ with $v>b$ minus the outward flux through the circular
arcs of the inner region. Adding back the arc flux, we obtain the
contribution of $D_e$ to $\mathcal O$, divided by $\delta_e$,
\[
 \int_{D_e\cap\{v>b\}} 2(1+t_e)L(v-1)\dd Y
 +\int_{D_e\cap\{v=b\}} \|Y\|W(g_e,b)\dd l ,
\]
since the outward unit normal on each arc is $Y/\|Y\|$.
If $D_e\cap\{v\le b\}$ is empty or a single point, use the whole
polygon directly, with zero arc integral.
Both terms are nonnegative by Lemma~\ref{lem:scalar}. A vertex of $Q$
beyond the cutoff gives a positive-area outer region on an incident
polygon and hence $\mathcal O>0$.

We group endpoint terms by tetrahedra $T$ of the triangulation,
even when several $T$ correspond to the same vertex of $Q$.
When $l_F=r_F$, the two endpoint terms add to zero. We retain both
in the sum so that each tetrahedron contributes all four terms
in \eqref{eq:tet}.
Combining \eqref{eq:edge}, \eqref{eq:tet}, \eqref{eq:residual} and
\eqref{eq:trunc}, with $y_F=1/v_F$, gives
\begin{equation}\label{eq:decomp}
 \begin{aligned}
 |K|-\alpha-\beta N
 ={}&(|K|-|Q|)+\mathcal O+
 \sum_{T:\,v_T\le b}\delta_Tv_T\left(\cD(v_T)+B(v_T)E_T/6\right)\\
 &+\sum_F\delta_F J_F+
 \sum_F\frac{\delta_F}{y_F}\int_{\mathcal I_F}\cL_F(w)\dd w .
 \end{aligned}
\end{equation}
Every term on the right is nonnegative. This proves \eqref{eq:out}
subject to the two lemmas.

Equality forces $K=Q$ by strict monotonicity of volume and $v_T\le b$
for all $T$. By \eqref{eq:D} and \eqref{eq:tet}, each $v_T=v_*$
and $E_T=0$. Linear independence implies $q_T=(v_*/4)\one$,
so every height $h_{T,F}$ is positive. Each dual interval has positive
length and $v_F+w^2\le v_*<b$ throughout it. Thus the continuous
nonnegative function $\cL_F$ vanishes on each interval. The equality
condition after \eqref{eq:residual} gives $G_T=G(s)$ for every $T$.
Lemma~\ref{lem:rigidity} identifies $P$ with $P_*$ and $K$ with $Q_*$
up to an orthogonal transformation. Conversely \eqref{eq:model} gives
equality for $Q_*$.

\section{An inequality for triangles with signed weights}\label{sec:triangle}

\begin{proof}[Proof of Lemma~\ref{lem:triangle}]
Since $\sum_i\lambda_i=1$ and $p_F$ is orthogonal to every edge
of $F$, the point $yp_F=U_F\lambda$ is the orthogonal projection of
$0$ onto the affine hull of $F$. Its squared distance to each vertex is
$1-y$, so it is the circumcentre. Let $\theta_i$ be the angle at vertex~$i$.
The sine rule and the signed areas of the triangles formed by the
circumcentre and the sides of $F$ give
\[
 k=2(1-y)\le2(1-1/b)<0.31,\qquad d_i=k\sin^2\theta_i,\qquad
 \lambda_i=\frac{\sin(2\theta_i)}{\sum_j\sin(2\theta_j)}.
\]
Indeed, the signed areas are $(1-y)\sin(2\theta_i)/2$ and
$\sum_i\sin(2\theta_i)=4\prod_i\sin\theta_i>0$.
A negative weight can occur only opposite the longest side.

In this proof put $t=1-g$, so that $\tau(g)=t/(2-t)$ in \eqref{eq:W}.
Write $z=v-1$, $u=\sqrt z$, $Q(t)=\sqrt{t(2-t)}$ and $Q_0=Q(d_0)$.
Averaging $\psi'$ on the segment from $\tau(g)$
to $z$ gives the divided difference of $\psi$ at these two points,
interpreted by continuity when they coincide. Thus \eqref{eq:W} gives
\begin{equation}\label{eq:Wt}
 W(1-t,v)=\frac1{12(2-t)}
 -2C\!\int_0^1\!\frac{x^2\dd x}{(1+zx^2)(2-t(1-x^2))}
 +\frac{4D}{u(t+uQ(t))}.
\end{equation}
On $0<t\le0.31$ the first two terms together have second derivative
at least $(1/6-4C\cdot8/105)/(2-t)^3>0$, using $\int_0^1x^2(1-x^2)^2\dd x=8/105$
and $C<0.16$. The last term is convex since $t+uQ(t)$ is positive
and concave. The derivative of $W(1-t,v)$ with respect to $t$ at
$t=d_0$ is $-\gamma(v)$. Thus $R_v$ is the nonnegative remainder in the
first-order Taylor expansion at $d_0$. For nonobtuse triangles all
$\lambda_i$ are nonnegative, proving \eqref{eq:remainder}.
If $\theta_1$ is obtuse and $d_1=\max_i d_i\le d_0$, the remainder
decreases up to $d_0$. As $\lambda_2,\lambda_3>0$, we obtain
\[
 \cR=R_v(d_1)+\sum_{i=2,3}\lambda_i\big(R_v(d_i)-R_v(d_1)\big)
 \ge R_v(d_1).
\]

\smallskip\noindent\textit{Comparison on either side of $d_0$.} It remains to consider $\theta_1$
obtuse and $d_1>d_0$. Since $v_F\le v\le b$, we have
$d_0<d_1\le k=2(1-1/v_F)\le2z/(1+z)$ and $z\le b-1$. Hence
$0.3<\sqrt{d_0/(2-d_0)}<u\le\sqrt{b-1}<0.43$.
Set $r=\sqrt t$, $\eta=\sqrt{2-t}$, $J_*=d_0+uQ_0$ and
$\omega=(2-t-d_0)/(Q(t)+Q_0)$.
Define $E(t)=\sqrt t\,R_v(t)/(t-d_0)^2$ by continuous extension at $d_0$.
The contribution of the last term of \eqref{eq:Wt} to $E(t)$ is
\[
 M(r)=\frac{4D}{uJ_*^2}\left[
 \frac{(1+u \omega)^2}{r+u\eta}+\frac{r u(1+\omega^2)}{2Q_0}\right].
\]
Indeed, for $J_0(t)=t+uQ(t)$, $J_*=J_0(d_0)$ and $\Delta=t-d_0$,
\[
 \frac{1/J_0(t)-1/J_*+J_0'(d_0)\Delta/J_*^2}{\Delta^2}
 =\frac{1}{J_*^2}\left(\frac{(1+u\omega)^2}{J_0(t)}+
                  \frac{u(1+\omega^2)}{2Q_0}\right),
\]
since $\omega$ is the secant slope of $Q$ and
$(\omega-Q'(d_0))/(t-d_0)=-(1+\omega^2)/(2Q_0)$ by $Q^2+(1-t)^2=1$.
The first two terms of \eqref{eq:Wt} contribute between
zero and $\sqrt t/[12(2-t)(2-d_0)^2]<0.0085$ by convexity of their sum
and concavity of the integral term with its minus sign. Here
$\sqrt{0.31}<0.557$ and $0.557/(12\cdot1.69\cdot1.8^2)<0.0085$.

The function $M$ decreases. For $t=1-\cos\theta$, $0<\theta<\pi/2$, we have
$\omega=\cot((\theta+\pi/5)/2)$, so $\dd \omega/\dd r=-(1+\omega^2)/\eta$.
Since $\mathrm d(r+u\eta)/\mathrm dr=1-ur/\eta >0$, the derivative
of the bracket is at most
\[
 u(1+\omega^2)\left[\frac1{2Q_0}-\frac{2(1+u\omega)}{\eta (r+u\eta)}\right]<0
\]
by $Q_0>0.58$, $\eta<1.42$ and $r+u\eta<1.18$. Put $M_*=M(\sqrt{d_0})$.
At this point $Q_0<0.588$, $J_*<0.445$, $\eta<1.35$, $\omega=s/Q_0>1.37$,
$\sqrt{d_0}<0.438$ and $4D>0.000768$. The first term alone gives
\[
 M_*>\frac{0.000768}{0.43\cdot0.445^2}
       \frac{1.41^2}{1.019}>0.017 .
\]
Thus $E(t)\ge M_*$ below $d_0$ and $E(t)\le M_*+0.0085<3M_*/2$
above it. Since $E(t)\ge0$, the lower bound may be used on both
sides of $d_0$ in the form
\[
 E(t)(t-d_0)^2\ \ge\ M_*\pplus{d_0-t}^2
       \qquad(0<t\le0.31),
\]
where $[x]_+=\max\{x,0\}$.

\smallskip\noindent\textit{Two positive contributions.} Write $r_1=-\cos\theta_1=\cos(\theta_2+\theta_3)>0$,
$w_i=\cos\theta_i$ for $i=2,3$, and $d_\mu=(w_2d_2+w_3d_3)/(w_2+w_3)$.
Since $\sin\theta_i=\sqrt{d_i/k}$, multiplication by
the positive factor $\sqrt k\sum_i\sin(2\theta_i)/2$ gives
\[
 \frac{\sqrt k}2\left(\sum_i\sin(2\theta_i)\right)\cR
 =\sum_i\cos\theta_i E(d_i)(d_i-d_0)^2 .
\]
Apply Jensen's inequality to $t\mapsto\pplus{d_0-t}^2$ using only
the two positive weights $w_2,w_3$. After normalization by their sum
we obtain
\[
 \sum_{i=2,3}w_i E(d_i)(d_i-d_0)^2
 \ge M_*\sum_{i=2,3} w_i\pplus{d_0-d_i}^2
 \ge M_*(w_2+w_3)\pplus{d_0-d_\mu}^2 .
\]
Here $w_2+w_3=2\cos((\theta_2+\theta_3)/2)
\cos((\theta_2-\theta_3)/2)\ge1+r_1$.
The remaining term has magnitude at most $3M_*r_1(d_1-d_0)^2/2$
because $d_1>d_0$. It suffices to show
\[
 (1+r_1)\pplus{d_0-d_\mu}^2>\tfrac32r_1(d_1-d_0)^2 .
\]
Writing $\zeta=\cos(\theta_2-\theta_3)$, we have
$w_2^2+w_3^2=1+r_1\zeta$ and $2w_2w_3=r_1+\zeta$. Hence
\[
 \frac{d_\mu}k=1-\frac{w_2^3+w_3^3}{w_2+w_3}
              =(1/2-r_1)\zeta+r_1/2 .
\]
Since $r_1\le \zeta \le1$, we obtain
$d_\mu\le k\max\{(1-r_1)/2,r_1(1-r_1)\}$.
Using $d_0>0.19$, $k<0.31$ and $r_1(1-r_1)\le1/4$ gives
$d_0-d_\mu>\min\{0.035+0.155r_1,0.1125\}$ and $d_1-d_0<0.12$.
Since $0.0216=\frac32(0.12)^2$, both branches suffice by
\[
 (0.035+0.155r_1)^2\ge4(0.035)(0.155)r_1>0.0216r_1,\qquad
 0.1125^2>0.0216\,r_1/(1+r_1).
\]
This proves the claim without imposing a positive lower bound on the angles of $F$.
\end{proof}

\section{The scalar estimates}\label{sec:scalar}
\begin{proof}[Proof of Lemma~\ref{lem:scalar}]
We first estimate derivatives on $1<v\le b$. This reduces the proof
of $3v\gamma-B>0$ to a single estimate at $v=b$.

\smallskip\noindent\textit{Signs of the derivatives.}
Put $\tau_*=\tau(s)=(1-s)/(1+s)$, $p=a-1$, $z=v-1$,
$r=\sqrt{\tau_*}$, $u=\sqrt z$ and $\mu=2/(1+s)^2$.
Evaluating $W$ and $\partial_gW$ at $g=s$ with $v$ fixed gives
\begin{equation}\label{eq:ST}
 \begin{aligned}
 w_0&=(1+\tau_*)/24-Y+Z,& \gamma&=-\mu/24+X+Z_c,\\
 Y&=C(1+\tau_*)\int_0^1\frac{x^2\dd x}{(1+\tau_*x^2)(1+zx^2)},&
 X&=C\mu \int_0^1\frac{x^2(1-x^2)\dd x}{(1+\tau_*x^2)^2(1+zx^2)},\\
 Z&=\frac{2D(1+\tau_*)}{ru(r+u)},&
 Z_c&=(e+j_*/(r+u))Z ,
 \end{aligned}
\end{equation}
where $e=\mu (1/(2\tau_*)-1/(1+\tau_*))$ and $j_*=\mu/(2r)$.
For a function $f$ and $j\ge0$ write $f_{[j]}=(-1)^jf^{(j)}(v)/j!$.
For $Y,X,Z,Z_c$ these quantities are positive by the integrals and the rule
\[
 -\frac{\mathrm d}{\mathrm dv}\big[u^{-i}(r+u)^{-k}\big]
 =\frac i2 u^{-i-2}(r+u)^{-k}+\frac k2u^{-i-1}(r+u)^{-k-1}
 \qquad(i,k\ge0).
\]
By \eqref{eq:calibration} and \eqref{eq:CD} below, $2.3<e<2.35$,
$0.94<j_*<0.95$, $r+u<0.755$, $Z\ge Z(b)>0.004$ and $C(1+\tau_*)<0.177$.
Since $e+j_* /(r+u)>3.5$, the product rule gives
$\gamma_{[j]}\ge 3.5 Z_{[j]}$ for $j\ge1$. For $j\ge2$ we have
\[
 Z_{[j]}\ge Z\binom{2j}{j}(4z)^{-j}>\frac{0.177}{2j+3}\ge Y_{[j]} .
\]
For the last inequality, differentiate the integral for $Y$ and
bound the denominators below by one. For the first, retain only the
term where all derivatives fall on $u^{-1}$ in $Z$. This lower bound
exceeds $0.043$ at $j=2$ and increases with $j$, the ratio being
$(2j+1)/(2(j+1)z)>1$. Thus $w_0''>0$ and $w_0'''<0$.

\smallskip\noindent\textit{The averages.} With $\xi=a+(v-a)x^2$, $\nu=2a^2/3$, we have
\[
 A=a\int_0^1 w_0(\xi)\dd x,\qquad
 B=a\int_0^1\left(\gamma-\frac{2a}3w_0-\nu(1-x^2)w_0'\right)(\xi)\dd x .
\]
Differentiation under the integral is justified on compact subintervals
of $(1,b]$. Thus $A''>0$ and $A'''<0$. For $j\ge1$ we have
\[
 B_{[j]}=a\int_0^1 x^{2j}\left(
 \gamma_{[j]}-\frac{2a}3(w_0)_{[j]}
 +\nu(j+1)(1-x^2)(w_0)_{[j+1]}\right)(\xi)\dd x .
\]
Since $(w_0)_{[j]}=Z_{[j]}-Y_{[j]}\le Z_{[j]}$ and $2a/3<0.77$,
the first two terms in parentheses have sum at least
$(1-0.77/3.5)\gamma_{[j]}$. The last term is nonnegative. This gives
$B'<0$ and $B''>0$ without any sign assumption on $w_0'$.

\smallskip\noindent\textit{A comparison of first derivatives.}
For $\lambda=u/(r+u)$ we have $\lambda '=\lambda (1-\lambda)/(2z)$, so
\[
 Z_{[1]}=\frac{1+\lambda}{2z}Z,\qquad Z_{[2]}=\frac{3+3\lambda+2\lambda^2}{8z^2}Z\le Z_{[1]}/z .
\]
Since $\lambda (b)>1/2$, $\gamma_{[1]}\ge3.5 Z_{[1]}(b)>0.05$.
Integrating the bound for $j=1$ in the formula for $B_{[j]}$ gives
$-B'>(a/3)(1-0.77/3.5)\cdot0.05>0.014$.
At $v=a$ use $\lambda<0.55$, $p>0.145$, $Z<0.0049$ and $r+u>0.70$. Then
$Z_{[1]}<0.027$, $Z_{[2]}<0.154$ and
\[
 \gamma_{[1]}\le C\mu (2/35)+(e+j_* /(r+u))Z_{[1]}
 +j_*\lambda Z/(2p(r+u))<0.12 .
\]
As $Y_{[1]}\le0.177/5$, $w_0''(a)\le2 Z_{[2]}(a)$ and
$\int_0^1 x^2(1-x^2)\dd x=2/15$, we get
$-B'(a)<(a/3)(0.12+0.028+4\nu\cdot0.154/5)<0.1$.
For $v\ge a$ this gives $-B'(v)\le-B'(a)<2\gamma_{[1]}(v)$.
For $v<a$, $\xi-1\ge p(1-x^2)$ and $\gamma_{[1]}(\xi)\le\gamma_{[1]}(v)$, so
\[
 -B'(v)\le\frac a3\left(2+\frac{2\nu}{3.5p}\right)\gamma_{[1]}(v)
 <2.1\,\gamma_{[1]}(v).
\]
Here the sum of the first two terms in the integrand is at most
$2\gamma_{[1]}(v)$ since $(2a/3)Y_{[1]}<0.028$. For the last term we used
\[
 (1-x^2)w_0''(\xi)\le
 \frac{2(1-x^2)Z_{[1]}(\xi)}{\xi-1}\le\frac{2\gamma_{[1]}(v)}{3.5p}.
\]
Finally $X\le C\mu (2/15)<\mu/24$. In $Z_c$, differentiating the
factor $u^{-1}$ alone gives $Z_c\le2z(Z_c)_{[1]}$. Therefore
$\gamma<2z\gamma_{[1]}$, and
\begin{equation}\label{eq:decrease}
 (3v\gamma-B)'<[2.1-3(2-v)]\gamma_{[1]}\le-0.3504\gamma_{[1]}<0 .
\end{equation}
Thus a single endpoint comparison suffices, even when $v<a$.
\smallskip\noindent\textit{Positivity of $W(g,b)$ and $L(z)$.} If $0<t_e\le b-1$, then
$d_e=1-g_e=2t_e/(1+t_e)<0.31$. Convexity in \eqref{eq:Wt} and
\eqref{eq:three} below give
\[
 W(g_e,b)\ge w_0(b)-\gamma(b)(d_e-d_0)
 >0.000175-0.12\cdot0.000212>0 .
\]
At $t_e=b-1$ this gives $L(b-1)>0$. For $z\ge b-1$ we have
\[
 z^{5/2}L'(z)=2C\int_0^{\sqrt z}\frac{x^4\dd x}{(1+x^2)^3}
 -\frac{3D}2\ge\frac{2C(0.18)^{5/2}}{5(1.18)^3}-\frac{3D}2>0,
\]
by restricting the integral to $[0,\sqrt{0.18}]$. This proves the last
two assertions of Lemma~\ref{lem:scalar}.

\smallskip\noindent\textit{Elementary evaluations.} We use $\Vo=1200/(105+47\sqrt5)$ and
\[
 2.236067977<\sqrt5<2.236067978,\qquad 3.141592653<\pi<3.141592654 .
\]
The first pair follows by squaring. For the second, use the Taylor
polynomials of degrees $13$ and $15$ for each arctangent in
$\pi=16\arctan(1/5)-4\arctan(1/239)$. Substitution in
\eqref{eq:calibration} gives
\begin{equation}\label{eq:CD}
 0.15938524<C<0.15938525,\qquad 0.0001925047<D<0.0001925049 .
\end{equation}
For $v\in\{v_*,b\}$, integration of $L$ in \eqref{eq:W} and
differentiation with respect to the lower endpoint give
\[
 \begin{aligned}
 \frac{w_0(v)}{1+\tau_*}
 &=\frac1{24}+C\frac{\psi(z)-\psi(\tau_*)}{z-\tau_*}+\frac{2D}{ru(r+u)},\\
 \gamma(v)&=\frac{\mu}{z-\tau_*}\left[(1+\tau_*)L(\tau_*)-\frac v{1+\tau_*}w_0(v)\right].
 \end{aligned}
\]
Here $2\tau_*\psi'(\tau_*)=(1+\tau_*)^{-1}-\psi(\tau_*)$ in $L(\tau_*)$.
Put $\Psi_n(x)=\sum_{j=0}^n(-x)^j/(2j+1)$. For $0<x<1$ the alternating
series gives $\Psi_{11}(x)<\psi(x)<\Psi_{12}(x)$. For $x=\tau_*,v_*-1,b-1$,
respectively, this bounds $\psi(x)$ within $10^{-9}$ of
$0.966882799$, $0.949270867$ and $0.944876318$.
Bracket square roots of rational interval endpoints by squaring
consecutive multiples of $10^{-9}$. The table encloses the two terms
after $1/24$ in each expression, scaled by $10^6$.
\[
 \begin{array}{l@{\qquad}r@{\qquad}r}
 \text{Expression}&\text{Term in }C&\text{Term in }D\\
 \hline
 L(\tau_*) &(-47083.828,-47083.822)&(5611.942,5611.949)\\
 w_0(v_*)/(1+\tau_*) &(-45561.045,-45561.030)&(3949.290,3949.295)\\
 w_0(b)/(1+\tau_*) &(-45184.024,-45184.012)&(3676.826,3676.831)
 \end{array}
\]
Add $10^6/24$ to each row sum. The second and third rows then give
$60.708<10^6w_0(v_*)<60.732$ and $176.304<10^6w_0(b)<176.324$
after multiplication by $1+\tau_*$. Substituting the first and third rows
directly into the formula for $\gamma(b)$, without intermediate rounding,
gives $209.738<10^6\gamma(b)<210.010$.
In particular,
\begin{equation}\label{eq:three}
 0.0606<10^3w_0(v_*)<0.0609,\qquad
 0.175<10^3w_0(b)<0.178,\qquad 0.208<10^3\gamma(b)<0.212 .
\end{equation}

\smallskip\noindent\textit{Estimates at $v_*$ and $b$.}
Put $\Delta_a=b-a$ and $\Delta_*=b-v_*$. By \eqref{eq:R0} and
\eqref{eq:zero}, $A(v_*)=0$ and
\[
 1.63<10^3 A'(v_*)=\frac{10^3 a w_0(v_*)}{2(v_*-a)}<1.64,\qquad
 1.665<10^3 B(v_*)=\tfrac34 v_*^2\,10^3 A'(v_*)<1.676 .
\]
As $A'$ is concave and increasing,
$\Delta_* (A'(v_*)+A'(b))/2\le A(b)\le \Delta_* A'(b)$. Substitute
$2\Delta_a A'(b)=a w_0(b)-A(b)$ to obtain
\[
 0.0312<10^3\frac{\Delta_* (2\Delta_a A'(v_*)+a w_0(b))}{4\Delta_a+\Delta_*}
 \le10^3 A(b)\le10^3\frac{\Delta_* a w_0(b)}{2\Delta_a+\Delta_*}<0.0361 .
\]
Hence $H(b)=a(bw_0(b)-A(b))/\Delta_a >0.00525$. Convexity of $B$ gives
$B'(a)\le(B(b)-B(v_*))/\Delta_* \le B'(b)$. Evaluating the first identity
in \eqref{eq:gamma} at $b$ gives
\[
 B(b)+2\Delta_a B'(b)=a\big(\gamma(b)-2H(b)/3\big).
\]
Using the two slope inequalities gives
\[
 0<B(v_*)-0.1\Delta_*<B(b)\le
 \frac{\Delta_* a(\gamma(b)-2H(b)/3)+2\Delta_a B(v_*)}{\Delta_*+2\Delta_a}<0.000715 .
\]
Since $B$ decreases, it is positive on $(1,b]$. By \eqref{eq:decrease}
and \eqref{eq:three},
\[
 10^3(3v\gamma(v)-B(v))\ge10^3(3b\gamma(b)-B(b))
 >3b\cdot0.208-0.715=0.0233168 .
\]
Also $\tfrac32(1-1/b)-d_0<0.0413$, so \eqref{eq:jump} follows from
$0.0312-0.0413\cdot0.715=0.0016705>0$. Convexity gives
$B(b)\ge B(v)+(b-v)B'(v)$, whence
$\kappa(v)\ge(3v-b)(-B'(v))-B(b)>\allowbreak (3-b)\cdot0.014-0.000715>0$.

\smallskip\noindent\textit{Choice of the cutoff.} Write $e_0(v)=\tfrac32(1-1/v)-d_0$
and $\Lambda(v)=A(v)-e_0(v)B(v)$. On $[v_*,b]$ we have
$e_0(v)\ge e_0(v_*)=d_0/8$, so $\Lambda(v_*)<0$.
Using \eqref{eq:zero}, the increase of $A'$, the decrease of $B$
and $-B'>0.014$, we obtain
\[
 \Lambda'(v)\ge A'(v_*)-\frac{3B(v_*)}{2v_*^2}+0.014\,\frac{d_0}{8}
 =-\frac{B(v_*)}{6v_*^2}+0.014\,\frac{d_0}{8}>0 .
\]
Thus $\Lambda$ increases to a positive value at $b$, while $3v\gamma-B$
decreases by \eqref{eq:decrease} and is still positive there.
\end{proof}

Lemmas~\ref{lem:scalar} and~\ref{lem:triangle} now establish the signs
used in \eqref{eq:decomp}. Together with the equality argument there,
this completes the proof of Theorem~\ref{thm:affine}.

\section*{Acknowledgement}
The author thanks the reader who suggested varying the regular cone
to obtain the bound for all $n\ge8$ in Proposition~\ref{prop:eight}
and provided detailed comments on both proofs.

\section*{AI use declaration}
The author used OpenAI's ChatGPT to help develop and check substantial
parts of both proofs, search the literature, and draft and revise the
manuscript. The author takes full responsibility for the content.

\end{document}